\documentclass[a4paper,11pt,reqno]{amsart}

\usepackage[T1]{fontenc}
\usepackage{lmodern}
\usepackage{amsmath,amssymb,amsthm,mathtools,mathrsfs}
\usepackage{geometry,hyperref,xcolor,microtype}

\AtBeginDocument{\begingroup\footnotesize\fontencoding{OT1}\selectfont\endgroup}

\allowdisplaybreaks

\definecolor{DarkBlue}{rgb}{0.1,0.1,0.55}
\definecolor{DarkRed}{rgb}{0.55,0.1,0.1}

\hypersetup{
  colorlinks=true,
  linkcolor=DarkBlue,
  citecolor=DarkRed,
  urlcolor=DarkBlue,
  pdftitle={The higher-dimensional Simon conjecture and intrinsic sectional curvature gaps},
  pdfauthor={Weiran Ding, Jianquan Ge, Fagui Li},
  pdfkeywords={Simon conjecture, minimal submanifold, sectional curvature, curvature rigidity}
}

\numberwithin{equation}{section}
\theoremstyle{plain}
\newtheorem{theorem}{Theorem}[section]
\newtheorem{proposition}[theorem]{Proposition}
\newtheorem{lemma}[theorem]{Lemma}
\newtheorem{corollary}[theorem]{Corollary}
\newtheorem{remark}[theorem]{Remark}
\theoremstyle{definition}

\newcommand{\R}{\mathbb{R}}
\newcommand{\Sph}{\mathbb{S}}
\newcommand{\Ric}{\operatorname{Ric}}
\newcommand{\ip}[2]{\langle #1,#2\rangle}
\newcommand{\norm}[1]{\lVert #1\rVert}
\newcommand{\N}[1]{\norm{#1}^2}
\newcommand{\B}{\mathcal{B}}
\newcommand{\PP}{\mathcal{P}}
\newcommand{\QQ}{\mathcal{Q}}
\newcommand{\Z}{\mathcal{Z}}
\newcommand{\eps}{\varepsilon}

\title[The higher-dimensional Simon conjecture]{The higher-dimensional Simon conjecture and intrinsic sectional curvature gaps}

\author[Weiran Ding]{Weiran Ding}
\thanks{Weiran Ding, School of Mathematical Sciences, South China Normal University, Guangzhou 510000, P.~R.~China. E-mail: \href{mailto:dingwr0806@m.scnu.edu.cn}{dingwr0806@m.scnu.edu.cn}}

\author[Jianquan Ge]{Jianquan Ge}
\thanks{Jianquan Ge, School of Mathematical Sciences, Laboratory of Mathematics and Complex Systems, Beijing Normal University, Beijing 100875, P.~R.~China. E-mail: \href{mailto:jqge@bnu.edu.cn}{jqge@bnu.edu.cn}}
\thanks{Jianquan Ge is partially supported by the NSFC (No. 12571049) and the Fundamental Research Funds for the Central Universities.}

\author[Fagui Li]{Fagui Li}
\thanks{Fagui Li (corresponding author), Frontier Interdisciplinary Domain, Beijing Institute of Technology, Zhuhai 519088, P.~R.~China. E-mail: \href{mailto:lifagui@bitzh.edu.cn}{lifagui@bitzh.edu.cn}}
\thanks{Fagui Li is partially supported by NSFC (No. 12501061), the Guangdong Provincial Association for Science and Technology Youth Talent Support Program (No. SKXRC2026424), and the Research Start-up Funding of Beijing Institute of Technology (No. 5640011253301).}

\date{}

\begin{document}

\begin{abstract}
Let $x\colon(M^n,g)\to\Sph^N(1)$ be a minimal isometric immersion of a closed connected manifold of dimension $n\ge2$. We prove that if all sectional curvatures lie in the interval $\bigl[\tfrac{n}{(r+1)(r+n)},\tfrac{n}{r(r+n-1)}\bigr]$ for some integer $r\ge1$, then they are constant and equal to one endpoint. This settles the higher-dimensional Simon conjecture and gives a new proof in dimension two. We also prove an intrinsic version in which any positive Laplace eigenvalue replaces the numerator $n$.
\end{abstract}

\maketitle

\section{Introduction}\label{sec:introduction}

In 1967, E. Calabi \cite{Cal} classified linearly full minimal immersions of round $2$-spheres into unit spheres. The admissible positive values of the Gaussian curvature are
\[
K(s) = \frac{2}{s(s+1)} \qquad (s = 1, 2, \dots).
\]
For each $s$, the round $2$-sphere of curvature $K(s)$ admits, up to congruence, a unique such immersion into $\Sph^{2s}(1)$, whose coordinate functions form a suitably normalized orthogonal basis of the space of real spherical harmonics of degree $s$.

At the 1980 New Orleans Conference on Harmonic Maps, U.~Simon proposed the following conjecture~\cite{KS,Simon1}. If the Gaussian curvature $K$ of a closed minimal surface in $\Sph^N(1)$ satisfies $K(s+1) \le K \le K(s)$ for some positive integer $s$, then $K$ is identically equal to one of the two endpoints.

The first two gaps, $1/3 \le K \le 1$ and $1/6 \le K \le 1/3$, were established in~\cite{BKSS,KS}. See also~\cite{Bolt88b,It88,LiSimon}. Simons-type integral identities yielded another proof of these gaps and quantitative oscillation bounds in the third interval $[1/10, 1/6]$~\cite{DGLPinching,third}. Building on work of Lin, Wang and Xu~\cite{LinWangXu}, we proved Simon's conjecture for every $s$ in~\cite{DGL}. For $n \ge 2$, write
\begin{equation}\label{degrees}
\mu_j = j(j+n-1) \text{ for } j \ge 0, \quad\text{and} \quad\kappa_{n,j}=\frac{n}{\mu_j} \text{ for }j\ge 1.
\end{equation}
If a closed minimal submanifold of $\Sph^N(1)$ has constant positive sectional curvature $K$, its universal Riemannian cover is a round sphere. By Takahashi's theorem~\cite{Tak}, the lifted immersion satisfies $-\Delta x=nx$. Its nonzero coordinate functions are therefore spherical harmonics of a common degree $j\ge1$, so $n=K\mu_j$. Conversely, each $\kappa_{n,j}$ in \eqref{degrees} is realized by the standard minimal immersion.

Our starting point for the higher-dimensional problem was the classical work of do Carmo and Wallach~\cite{DW} on minimal isometric immersions of round spheres into unit spheres. As in Calabi's construction, their standard minimal immersion of degree $j$ is obtained by taking as coordinate functions a suitably normalized orthogonal basis of the space of real spherical harmonics of degree $j$ on $\Sph^n$. For $n\ge3$, they proved that the standard minimal immersion is unique up to congruence among full minimal isometric immersions of degrees $j=1,2,3$. For every $j\ge4$, however, the round $n$-sphere of curvature $\kappa_{n,j}$ admits a continuous family of pairwise noncongruent full minimal isometric immersions into a unit sphere.

This flexibility of the immersion naturally raises a question about the rigidity of the induced metric. In the spirit of Simon's conjecture, one may ask whether a closed minimal submanifold of a unit sphere must have constant sectional curvature whenever all its sectional curvatures lie between two consecutive values in \eqref{degrees}.

All manifolds are connected and all immersions are smooth. We write $S^n$ for the smooth $n$-sphere and $\Sph^n=\Sph^n(1)$ for the unit round sphere. Bounds on $\sec_g$ hold pointwise on every tangent two-plane.

For $n\ge3$, Itoh's first gap theorem~\cite{Ito,Ito2} requires only $\sec_g\ge n/(2(n+1))$, after passing to the orientable cover if necessary and restricting to the smallest totally geodesic subsphere containing the image. For rotationally symmetric metrics on $S^n$ with $n\ge3$, we proved every gap $r\ge1$ in~\cite[Theorem~1.5]{DGL} under the bounds
\[
\Ric_g\ge(n-1)\kappa_{n,r+1}g,\qquad \sec_g\le\kappa_{n,r}.
\]
In~\cite[Conjecture~6.4]{DGL} we asked whether the stronger lower bound $\sec_g\ge\kappa_{n,r+1}$ allows one to drop rotational symmetry. Our first theorem answers this question on every closed connected manifold.

\begin{theorem}\label{main}
Let $x\colon(M^n,g)\to\Sph^N(1)$ be a smooth minimal isometric immersion of a closed connected manifold, where $N \ge n \ge 2$. Suppose that for some integer $r \ge 1$ every tangent two-plane satisfies
\begin{equation}\label{eq:pinching}
\kappa_{n,r+1}\coloneqq\frac{n}{(r+1)(r+n)} \le \sec_g \le \frac{n}{r(r+n-1)}\eqqcolon\kappa_{n,r}.
\end{equation}
Then either $\sec_g \equiv \kappa_{n,r+1}$ or $\sec_g \equiv \kappa_{n,r}$ on $M$.
\end{theorem}

By Takahashi's theorem~\cite{Tak}, $-\Delta_g x=nx$. The same rigidity holds for a single nonzero solution of $-\Delta_g f=\lambda f$ with the curvature bounds scaled accordingly.

\begin{theorem}\label{intrinsic}
Let $(M^n,g)$ be a smooth closed connected Riemannian manifold of dimension $n \ge 2$, and let $\lambda > 0$ be an eigenvalue of $-\Delta_g$. If, for some integer $r \ge 1$,
\begin{equation}\label{eq:intrinsic}
\frac{\lambda}{\mu_{r+1}}\coloneqq\frac{\lambda}{(r+1)(r+n)} \le \sec_g \le \frac{\lambda}{r(r+n-1)}\eqqcolon\frac{\lambda}{\mu_r},
\end{equation}
then $\sec_g$ is constant and equals $\lambda/\mu_{r+1}$ or $\lambda/\mu_r$.
\end{theorem}

In dimension two, Theorem~\ref{main} gives a new proof of Simon's conjecture. In our earlier proof~\cite[Theorems~1.2 and~1.3]{DGL}, we compared the ordered Laplace eigenvalues on $S^2$ with those of the round spheres of curvatures $K(r)$ and $K(r+1)$. The upper comparison can fail in higher dimensions. Indeed, $S^3$ admits Berger metrics with $0<\sec_g\le1$ and volume smaller than that of the unit round sphere, so by Weyl's law their eigenvalues exceed the corresponding round eigenvalues for all sufficiently large indices. Here we work directly with the eigenfunction equation, an approach that applies in every dimension $n\ge2$.

The two theorems share a curvature identity. Write $Q=\Ric_g/(n-1)$ and let $a<b$ be the curvature bounds in \eqref{eq:intrinsic}. For a solution of $-\Delta_g f=\lambda f$, Proposition~\ref{prop:vanish} gives
\[
(Q-aI)(bI-Q)\nabla f=0.
\]
For Theorem~\ref{main}, we take $\lambda=n$ and use all the coordinate functions of $x$. Isometry allows us to take a trace and conclude that $(Q-aI)(bI-Q)$ vanishes on the whole tangent space. For Theorem~\ref{intrinsic}, we use the symmetry of the Hessian and the geometry of curvature nullity to pass from a single gradient direction to all two-planes. Section~\ref{sec:vanishing} reduces the proof of the curvature identity to showing that a nonnegative integral vanishes. Spherical harmonics reappear in Section~\ref{sec:prelim}, this time on each fibre $S_pM$ of the unit tangent bundle. The lift $u(p,\xi)=\sqrt{n}\,df_p(\xi)$ has degree one in $\xi$, and the geodesic vector field splits into operators that raise and lower the degree by one. We derive a Bochner identity and commutation formulas for these operators. In Section~\ref{sec:chain} we start with $u$ and solve a finite sequence of linear elliptic equations to compare quadratic forms at successive fibre degrees. This comparison proves the required vanishing. Finally we complete the proofs of both theorems.

\section{A curvature identity in the gradient direction}\label{sec:vanishing}

Let $(M^n,g)$ be a closed connected Riemannian manifold of dimension $n\ge2$. Fix an integer $r\ge1$ and a number $\lambda>0$, and put
\begin{equation}\label{bounds}
a=\frac{\lambda}{\mu_{r+1}},\qquad b=\frac{\lambda}{\mu_r},\qquad Q=\frac{\Ric_g}{n-1},
\end{equation}
where we view $Q$ as a symmetric endomorphism of $TM$. Suppose $a\le\sec_g\le b$. For any unit vector $v$, completing $v$ to an orthonormal basis gives
\begin{equation}\label{average-sec}
\ip{Qv}{v}=\frac{1}{n-1}\sum_{i=2}^n\sec_g(v\wedge e_i).
\end{equation}
Thus $aI\le Q\le bI$. If $Qv=cv$ for $c=a$ or $b$, every plane through $v$ has curvature $c$, since the basis in \eqref{average-sec} is arbitrary. In particular, $a$ and $b$ cannot both occur as eigenvalues of $Q$ at the same point. Otherwise two corresponding unit vectors would span a plane of curvature both $a$ and $b$.

The polynomial $(t-a)(b-t)$ is nonnegative on $[a,b]$ and vanishes precisely at the endpoints. For a smooth real function $f$, define
\begin{equation}\label{initG}
G(f)=n^2\int_M\ip{(Q-aI)(bI-Q)\nabla f}{\nabla f}\,d\mu_g .
\end{equation}
The factor $n^2$ comes from the normalization of the first fibre degree in Lemma~\ref{lem:first-mode}. We use the convention $\Delta_g=\operatorname{div}_g\nabla$.

\begin{proposition}\label{prop:vanish}
Let $a,b,Q$ be as in \eqref{bounds} and suppose $a\le\sec_g\le b$. Then $G(f)=0$ for every smooth real solution of $-\Delta_g f=\lambda f$.
\end{proposition}

This proposition plays a central role in the proofs of Theorems~\ref{main} and~\ref{intrinsic}, and we devote Sections~\ref{sec:prelim} and~\ref{sec:chain} to its proof. Since $(Q-aI)(bI-Q)$ is positive semidefinite, the integrand in \eqref{initG} is continuous and nonnegative. Thus $G(f)=0$ is equivalent to the pointwise identity
\begin{equation}\label{direction}
(Q-aI)(bI-Q)\nabla f=0.
\end{equation}
Replacing $g$ by $\widehat g=\lambda g$ divides $-\Delta_g$, $\sec_g$, $a,b,Q$ and $\nabla f$ by $\lambda$. Thus the left side of \eqref{direction} scales by $\lambda^{-3}$, and it suffices to prove Proposition~\ref{prop:vanish} with $\lambda=1$. In Sections~\ref{sec:prelim} and~\ref{sec:chain} all quantities, including $G(f)$, refer to $\widehat g$. We omit the metric subscript on differential operators and use
\begin{equation}\label{scale}
-\Delta f=f,\qquad a=\frac1{\mu_{r+1}},\qquad b=\frac1{\mu_r},\qquad Q=\frac{\Ric_{\widehat g}}{n-1}.
\end{equation}

\section{Fibre harmonics and the Bochner identity}\label{sec:prelim}

To prove Proposition~\ref{prop:vanish}, we compare derivatives of different harmonic degrees. We keep the normalization \eqref{scale} and use the curvature conventions
\begin{align*}
R(X,Y)Z &= \nabla_X\nabla_Y Z - \nabla_Y\nabla_X Z - \nabla_{[X,Y]}Z, \\
R(X,Y,Z,W) &= \ip{R(X,Y)W}{Z},
\end{align*}
so that $R(X,Y,X,Y) = \sec(X\wedge Y)$ for an orthonormal pair $X,Y$. The successive differences in \eqref{degrees} and the corresponding curvature widths are
\begin{equation}\label{beta}
\beta_j=\mu_j-\mu_{j-1}=n+2j-2,\qquad
\eps_j=\beta_j(b-a)\qquad(j\ge1).
\end{equation}
Let $\pi:SM\to M$ be the unit tangent bundle, with rotation-invariant probability measure on each sphere $S_pM$. Denote the fibre of a vector bundle $E$ by $E(p)$ and its smooth sections by $C^\infty(E)$. The space $E_j(p)$ consists of the restrictions to $S_pM$ of real homogeneous harmonic polynomials of degree $j$ on $T_pM$. Thus $C^\infty(E_j)\subset C^\infty(SM)$ and $C^\infty(E_0)=C^\infty(M)$ by pullback. We identify vectors with covectors via $\widehat g$.

The bundle $\pi^*TM$ has fibre $T_pM$ at $(p,\xi)$. Its subbundle $\xi^\perp$ consists of vectors orthogonal to $\xi$. We use horizontal differentiation, the spherical gradient and the geodesic vector field,
\begin{equation}\label{derivatives}
\begin{aligned}
\nabla &: C^\infty(SM)\longrightarrow C^\infty(\pi^*TM),\\
\nabla^v &: C^\infty(SM)\longrightarrow C^\infty(\xi^\perp),\\
X&=\nabla_\xi:C^\infty(SM)\longrightarrow C^\infty(SM),\\
\nabla^\perp&=\nabla-\xi X:C^\infty(SM)\longrightarrow C^\infty(\xi^\perp).
\end{aligned}
\end{equation}
Thus $\nabla^\perp u=\nabla u-(Xu)\xi$ for all $u\in C^\infty(SM)$. On sections of $\pi^*TM$ we use the pullback connection, so $X$ also maps $C^\infty(\pi^*TM)$ to itself. Since parallel transport preserves $E_j$, for $y\in C^\infty(E_j)$ we have
\[
\nabla y(p,\cdot)\in E_j(p)\otimes T_pM,\qquad Xy=\xi\cdot\nabla y.
\]
To decompose this contraction, fix an orthonormal frame parallel at $p$, sum repeated indices and write $\partial=(\partial_i)$ and $\Delta_\xi$ for the Euclidean gradient and Laplacian of homogeneous extensions in the fibre variables.

When $y$ has degree $j$, contracting $\nabla y$ with $\xi$ can only raise or lower the degree by one (see also~\cite[Section~4.1]{CLMS}).

\begin{lemma}\label{lem:contraction}
Let $j\ge1$ and $W\in E_j(p)\otimes T_pM$. For the homogeneous extensions put $Y=\xi_iW_i$ and $V=\partial_iW_i$. Then
\[
Y=Y_++|\xi|^2Y_-,\qquad Y_-=\frac V{\beta_j},\qquad
Y_\pm|_{S_pM}\in E_{j\pm1}(p).
\]
For $W=\nabla y$ the two terms on the sphere are $X_\pm y$, where
\begin{equation}\label{harmonicX}
\begin{aligned}
X&=X_++X_-,\qquad X_\pm:C^\infty(E_j)\longrightarrow C^\infty(E_{j\pm1}),\\
X_-y&=\frac{\partial_i(\nabla_i y)}{\beta_j},\qquad
X_+y=\xi_i\nabla_i y-X_-y\qquad(j\ge1).
\end{aligned}
\end{equation}
For $j=0$ we take $E_{-1}=0$, $X_+=X$ and $X_-=0$.
\end{lemma}

\begin{proof}
Each $\partial_iW_i$ is harmonic and homogeneous of degree $j-1$, so the same holds for $V$. The product rule and Euler's identity give
\[
\Delta_\xi Y=2V,\qquad\Delta_\xi(|\xi|^2V)=2nV+4\xi\cdot\partial V=2\beta_jV.
\]
Thus $Y_+=Y-|\xi|^2V/\beta_j$ is harmonic of degree $j+1$. On the unit sphere the two summands are orthogonal since their degrees differ. Applying this to $W=\nabla y$ gives \eqref{harmonicX}. When $j=0$, $Xy$ is linear in $\xi$.
\end{proof}

The kernel of radial contraction accounts for the remaining component of $\nabla y$. We denote this kernel and the associated projection by
\begin{equation}\label{fibre}
\begin{aligned}
\Z_j(p)&=\{z\in E_j(p)\otimes T_pM:\xi\cdot z(\xi)=0\ \text{for all }\xi\in S_pM\},\\
\Pi_j&:L^2(S_pM,T_pM)\longrightarrow\Z_j(p).
\end{aligned}
\end{equation}
Here $\Pi_j$ is the fibrewise orthogonal projection. Parallel transport preserves $\Z_j$ and commutes with $\Pi_j$, so $\Pi_j$ maps smooth sections of $\pi^*TM$ to smooth sections of $\Z_j$.

We use $\ip{\cdot}{\cdot}$ and $\norm{\cdot}$ for the real $L^2$ pairing and norm, integrating over $S_pM$ for fibrewise identities and then over $M$ for global ones. The formal adjoint of a differential operator $D:C^\infty(E)\to C^\infty(F)$ is defined by
\[
D^*:C^\infty(F)\longrightarrow C^\infty(E),\qquad
\ip{Dy}{z}=\ip{y}{D^*z}.
\]
For fibre maps we take the adjoint in the fibre pairing.

The two scalar harmonics in Lemma~\ref{lem:contraction} together with $\Pi_jW$ determine $W$ uniquely.

\begin{lemma}\label{lem:direct-sum}
For $p\in M$ and $j\ge1$, the map
\begin{equation}\label{decomW}
\begin{aligned}
E_j(p)\otimes T_pM&\simeq E_{j+1}(p)\oplus E_{j-1}(p)\oplus\Z_j(p),\\
W&\mapsto(Y_+,Y_-,\Pi_jW)
\end{aligned}
\end{equation}
is an isomorphism. The inverse images of the three summands are mutually orthogonal in $L^2(S_pM,T_pM)$.
\end{lemma}

\begin{proof}
Put $a_1=0$, $a_j=1/(n+j-3)$ for $j\ge2$ and $m_j=1+(j-1)a_j$. For $q_\pm\in E_{j\pm1}(p)$ define
\[
W_+(q_+)=\frac{\partial q_+}{j+1},\qquad
W_-(q_-)=m_j\xi q_--a_j|\xi|^2\partial q_- .
\]
Both fields are homogeneous of degree $j$. The first is harmonic, and
\[
\Delta_\xi W_-(q_-)
=2\bigl(1-(n+j-3)a_j\bigr)\partial q_-=0,
\]
where $\partial q_-=0$ for $j=1$. Euler's identity gives $\xi\cdot W_+(q_+)=q_+$ and $\xi\cdot W_-(q_-)=|\xi|^2q_-$. To check orthogonality, recall that a homogeneous polynomial $\varphi$ of degree $d$ satisfies
\[
\int_{S_pM}\partial_i\varphi=(n+d-1)\int_{S_pM}\xi_i\varphi .
\]
Indeed, apply the divergence theorem on $S_pM$ to $\varphi\nabla^v\xi_i$ and use $\Delta_{S_pM}\xi_i=-(n-1)\xi_i$. Applying the formula to $q_+W_i$ and using $V\perp q_+$ gives
\[
\ip{W}{W_+(q_+)}
=\frac{\beta_{j+1}\ip{Y}{q_+}-\ip{V}{q_+}}{j+1}
=\frac{\beta_{j+1}}{j+1}\ip{Y_+}{q_+}.
\]
Also, $\partial q_-$ has harmonic components of degree $j-2$ or vanishes, so
$\ip{W}{W_-(q_-)}=m_j\ip{Y_-}{q_-}$.
These two pairings show that the images of the lifts are orthogonal to each other and to $\Z_j(p)$. The inverse of \eqref{decomW} is therefore
\[
(q_+,q_-,z)\longmapsto W_+(q_+)+W_-(q_-)+z .
\]
Indeed the contractions recover $q_\pm$, the projection recovers $z$, and any field with all three components zero lies in $\Z_j(p)\cap\Z_j(p)^\perp$.
\end{proof}

We next identify the mixed component in degree one and show why the higher mixed components vanish on surfaces.

\begin{lemma}\label{lem:mixed-fibres}
We have $\Z_0=0$ and $\Z_1(p)=\{\xi\mapsto B\xi:B^*=-B\}$. Moreover,
\begin{equation}\label{circle}
n = 2 \quad \Longrightarrow \quad \Z_j = 0 \qquad (j \ge 2).
\end{equation}
\end{lemma}

\begin{proof}
A constant vector perpendicular to every $\xi$ vanishes, and $\xi\cdot B\xi=0$ for every $\xi$ precisely when $B$ is skew-symmetric.
In dimension two, use polar coordinates $\xi = (\cos\theta, \sin\theta)$ on a single tangent plane. Any $z\in\Z_j(p)$ has the form $z = A\cos(j\theta) + B\sin(j\theta)$ with $A, B \in \R^2$. For $j \ge 2$, the frequencies $j-1$ and $j+1$ in $\xi\cdot z \equiv 0$ are both nonzero and distinct, forcing $A_1 \pm B_2 = B_1 \pm A_2 = 0$ and hence $z = 0$.
\end{proof}

We normalize the raising and mixed operators so that both enter the Bochner identity with unit coefficients. Put $d_0^0=\sqrt n$ and set
\begin{equation}\label{DH}
\begin{aligned}
D_j&=d_j^0 X_+: C^\infty(E_j)\longrightarrow C^\infty(E_{j+1}) &&(j\ge0),\\
H_j&=h_j\Pi_j\nabla:C^\infty(E_j)\longrightarrow C^\infty(\Z_j) &&(j\ge1),\\
d_j^0&=\sqrt{\frac{\beta_j\beta_{j+1}}{(j+1)(n+j-2)}} &&(j\ge1),\\
h_j&=\sqrt{\frac{\beta_j}{j(n+j-2)}} &&(j\ge1).
\end{aligned}
\end{equation}

Integration by parts along the geodesic flow expresses the adjoint of $D_j$ in terms of the lowering operator $X_-$.

\begin{lemma}\label{lem:adjoint}
On functions and on sections of $\pi^*TM$ we have $X^*=-X$. For $j\ge0$,
\[
D_j^*=-d_j^0 X_-:C^\infty(E_{j+1})\longrightarrow C^\infty(E_j).
\]
\end{lemma}

\begin{proof}
For $u,v\in C^\infty(SM)$, define a vector field on $M$ by
\[
F(p)=\int_{S_pM}u(p,\xi)v(p,\xi)\xi\,d\sigma_p(\xi),
\]
where $d\sigma_p$ is the normalized spherical measure.
Since parallel transport preserves $d\sigma_p$, differentiation
in an orthonormal frame parallel at $p$ gives
\[
\operatorname{div}F(p)
=\int_{S_pM}\xi\cdot\nabla(uv)\,d\sigma_p
=\int_{S_pM}\bigl((Xu)v+u(Xv)\bigr)\,d\sigma_p.
\]
As $M$ is closed, the divergence theorem yields
\[
\ip{Xu}{v}+\ip{u}{Xv}
=\int_M\operatorname{div}F\,d\operatorname{vol}_{\widehat g}=0.
\]
Thus $X^*=-X$. The same argument applies to sections of
$\pi^*TM$ by metric compatibility.
For $y\in C^\infty(E_j)$ and $z\in C^\infty(E_{j+1})$,
the orthogonality of distinct harmonic degrees and
\eqref{harmonicX} give
\[
\ip{X_+y}{z}=\ip{Xy}{z}
=-\ip{y}{Xz}=-\ip{y}{X_-z}.
\]
The formula for $D_j^*$ now follows from \eqref{DH}.
\end{proof}

For the curvature term, define $J_\xi:T_pM\to T_pM$ by
$\ip{J_\xi v}{w}=R(\xi,v,\xi,w)$. It preserves $\xi^\perp$ and kills $\xi$. On a fixed fibre, for $j\ge1$, define
\begin{equation}\label{jacobiop}
\begin{aligned}
J_\xi&:\xi^\perp\longrightarrow\xi^\perp,\\
U_j&=\frac{\nabla^v}{\sqrt{j(n+j-2)}}:E_j(p)\longrightarrow L^2(S_pM,\xi^\perp),\\
A_j&=\beta_j U_j^*J_\xi U_j:E_j(p)\longrightarrow E_j(p).
\end{aligned}
\end{equation}
Here $J_\xi$ acts by pointwise multiplication and $A_j$ acts fibrewise. Since $-\Delta_{S_pM}$ has eigenvalue $j(n+j-2)$ on $E_j(p)$, integration by parts shows that $U_j$ is an isometry.

The norms of the three components in Lemma~\ref{lem:direct-sum} will give both the Bochner formula below and the expression for the connection Laplacian in Lemma~\ref{lem:connection}.

\begin{lemma}\label{lem:fibre-decomp}
Fix $p\in M$ and $j\ge1$. For $W=(W_i)\in E_j(p)\otimes T_pM$, use homogeneous extensions to set
\[
Y=\xi_iW_i,\qquad V=\partial_iW_i,\qquad
Y_-=\frac{V}{\beta_j},\qquad Y_+=Y-|\xi|^2Y_-.
\]
As in the proof of Lemma~\ref{lem:direct-sum}, put $a_1=0$, $a_j=1/(n+j-3)$ for $j\ge2$, and $m_j=1+(j-1)a_j$. Then $Y_\pm|_{S_pM}\in E_{j\pm1}(p)$, and in $L^2(S_pM,T_pM)$ we have the orthogonal decomposition and norm identity
\begin{equation}\label{decomp}
\begin{aligned}
W&=\underbrace{\left(\xi Y_++\frac{\nabla^vY_+}{j+1}\right)}_{W_+}+\underbrace{\left(\xi Y_--a_j\nabla^vY_-\right)}_{W_-}+\Pi_jW,\\
\N{W}&=\frac{\beta_{j+1}}{j+1}\N{Y_+}
       +m_j\N{Y_-}+\N{\Pi_jW}.
\end{aligned}
\end{equation}
For $W\in C^\infty(E_j\otimes TM)$, the norm identity also holds after integration over $M$.
\end{lemma}

\begin{proof}
By Lemma~\ref{lem:contraction}, $Y_\pm$ are harmonic of degrees $j\pm1$. On $S_pM$ we have $\partial q=k\xi q+\nabla^v q$ for $q\in E_k(p)$. Inserting this in the inverse of the map in \eqref{decomW} gives
\[
\begin{aligned}
W_+(Y_+)&=\xi Y_++\frac{\nabla^vY_+}{j+1},\\
W_-(Y_-)&=\bigl(m_j-(j-1)a_j\bigr)\xi Y_--a_j\nabla^vY_-
          =\xi Y_--a_j\nabla^vY_- .
\end{aligned}
\]
The three summands are orthogonal by Lemma~\ref{lem:direct-sum}. Since radial fields are pointwise perpendicular to vertical gradients and $\N{\nabla^v q}=k(n+k-2)\N{q}$ for $q\in E_k(p)$, we obtain
\begin{align*}
\N{W}&=\N{W_+}+\N{W_-}+\N{\Pi_jW}\\
&=\N{Y_+}+\frac{\N{\nabla^vY_+}}{(j+1)^2}+\N{Y_-}+(a_j)^2\N{\nabla^vY_-}+\N{\Pi_jW}\\
&=\left(1+\frac{n+j-1}{j+1}\right)\N{Y_+}+\bigl(1+(a_j)^2(j-1)(n+j-3)\bigr)\N{Y_-}+\N{\Pi_jW}\\
&=\frac{\beta_{j+1}}{j+1}\N{Y_+}+m_j\N{Y_-}+\N{\Pi_jW},
\end{align*}
as claimed. Integration over $M$ gives the global identity.
\end{proof}

We next compute the contribution of curvature to the horizontal derivative. The infinitesimal rotations $L_{ik}$ act on $E_j(p)$ and define an endomorphism $\mathcal L$ of $E_j(p)\otimes T_pM$ by
\[
L_{ik}=\xi_i\partial_k-\xi_k\partial_i,\qquad
(\mathcal L W)_i=-L_{ik}W_k .
\]
We compute $\ip{\mathcal L\nabla y}{\nabla y}$ in two ways, first by working on each fibre and then by commuting horizontal derivatives.

\begin{lemma}\label{lem:rotation}
For $j\ge1$ and $W\in E_j(p)\otimes T_pM$, with $Y,V$ as in Lemma~\ref{lem:contraction}, we have
\[
\ip{\mathcal L W}{W}=\beta_{j+1}\N{Y}-2\ip{Y}{V}-\N{W}.
\]
For $y\in C^\infty(E_j)$, $j\ge1$, the global pairing satisfies
\[
\ip{\mathcal L\nabla y}{\nabla y}
=-\ip{J_\xi\nabla^v y}{\nabla^v y}.
\]
\end{lemma}

\begin{proof}
By the product rule, $(\mathcal L W)_i=\partial_iY-W_i-\xi_i V$. The spherical integration formula in the proof of Lemma~\ref{lem:direct-sum}, applied to $YW_i$ of degree $2j+1$, gives
\[
\int_{S_pM}(\partial_iY)W_i
=\beta_{j+1}\int_{S_pM}Y^2-\int_{S_pM}YV .
\]
Pairing with $W$ gives the first formula. For the second, use a frame parallel at the base point and put $R_{ikab}=R(e_i,e_k,e_a,e_b)$. The curvature of the horizontal lift acts on the fibre variable by
\[
[\nabla_i, \nabla_k]y = -R_{ikab}\xi_b\partial_a y = \sum_{a<b} R_{ikab} L_{ab} y.
\]
Parallel transport preserves the spherical measure and the tensor of rotations $L_{ik}$. Horizontal integration by parts on the closed manifold and $L_{ki}=-L_{ik}$ therefore give
\begin{align*}
\ip{\mathcal L\nabla y}{\nabla y}
&=-\sum_{i,k}\ip{L_{ik}\nabla_k y}{\nabla_i y}
 =\sum_{i<k}\ip{L_{ik}[\nabla_i,\nabla_k]y}{y}\\
&=-\sum_{i<k,\,a<b}\ip{R_{ikab}L_{ab}y}{L_{ik}y},
\end{align*}
where the last step uses $L_{ik}^*=-L_{ik}$ on each sphere. Since
$L_{ik}y=\xi_i(\nabla^v y)_k-\xi_k(\nabla^v y)_i$, the sum without the minus sign is the integral of $R(\xi,\nabla^v y,\xi,\nabla^v y)$. This gives the asserted identity.
\end{proof}

Substituting the norm formula \eqref{decomp} into Lemma~\ref{lem:rotation} gives the localized Pestov identity with the normalization \eqref{DH} (see~\cite[Proposition~6.2]{CLMS} for its relation to the Weitzenb\"ock formula).

\begin{lemma}\label{lem:bochner}
On $C^\infty(E_j)$ with $n\ge2$ and $j\ge1$ we have
\begin{equation}\label{base}
\begin{aligned}
\B_j &:= D_{j-1}D_{j-1}^* + H_j^*H_j = D_j^*D_j + A_j, \\
\beta_j a I &\le A_j \le \beta_j b I.
\end{aligned}
\end{equation}
\end{lemma}

\begin{proof}
Take $W=\nabla y$. By \eqref{harmonicX}, $Y_\pm=X_\pm y$ and $V=\beta_jY_-$. Using Lemma~\ref{lem:fibre-decomp} in the two identities of Lemma~\ref{lem:rotation} gives
\begin{align*}
-\ip{J_\xi\nabla^v y}{\nabla^v y}
&=\beta_{j+1}\left(1-\frac1{j+1}\right)\N{X_+y}\\
&\quad+(\beta_{j+1}-2\beta_j-m_j)\N{X_-y}-\N{\Pi_j\nabla y}.
\end{align*}
Multiplication by $h_j^2$ gives the coefficients
\begin{align*}
h_j^2\beta_{j+1}\left(1 - \frac{1}{j+1}\right) &= (d_j^0)^2, \\
h_j^2(\beta_{j+1} - 2\beta_j - m_j) &= -(d_{j-1}^0)^2.
\end{align*}
For $j=1$ the second coefficient is $h_1^2(1-n)=-n$ for all $n\ge2$. By Lemma~\ref{lem:adjoint} and \eqref{jacobiop} we obtain
\[
\N{D_j y}-\N{D_{j-1}^*y}-\N{H_j y}=-\ip{A_jy}{y}.
\]
Polarization proves the operator identity. The sectional bounds give $aI\le J_\xi\le bI$ on $\xi^\perp$, and $U_j^*U_j=I$ transfers these bounds to $A_j/\beta_j$.
\end{proof}

In Section~\ref{sec:chain} we will solve an equation with a shifted Bochner operator and right-hand side $D_{j-1}x$. The lower curvature bound in \eqref{base} gives both existence and uniqueness.

\begin{lemma}\label{lem:density}
For $j\ge1$ and constants $P,\chi\ge0$, the operator
\[
\B_j+PI+\chi H_j^*H_j:C^\infty(E_j)\longrightarrow L^2(E_j)
\]
has dense range in $L^2(E_j)$ and maps $C^\infty(E_j)$ isomorphically onto itself.
\end{lemma}

\begin{proof}
Up to a nonzero scalar, the principal symbol of $D_j$ at a real covector $\eta\ne0$ is the projection of $(\xi\cdot\eta)y$ onto $E_{j+1}(p)$. If this projection vanishes, $|\xi|^2$ divides $(\xi\cdot\eta)y$ by the harmonic decomposition. Since $|\xi|^2$ is irreducible over $\R$ for $n\ge2$, it divides $y$. A harmonic polynomial divisible by $|\xi|^2$ vanishes. Applying the same argument to the real and imaginary parts shows that the symbol remains injective after complexification. Hence $D_j^*D_j+\chi H_j^*H_j$ has positive definite principal symbol, and \eqref{base} gives ellipticity of the stated operator.

If $y\in L^2(E_j)$ is orthogonal to the range, formal self-adjointness gives $(\B_j+PI+\chi H_j^*H_j)y=0$ in distributions. By elliptic regularity~\cite[Lemma~1.3.5]{Gilkey}, $y$ is smooth. By Lemma~\ref{lem:bochner},
\[
0=\N{D_jy}+\ip{A_jy}{y}+P\N{y}+\chi\N{H_jy}
\ge(\beta_j a+P)\N{y}.
\]
Since $a>0$, it follows that $y=0$. Write $T=\B_j+PI+\chi H_j^*H_j$. The same estimate gives
\[
\norm{Tz}\ge(\beta_j a+P)\norm{z}\qquad(z\in C^\infty(E_j)).
\]
Thus $T$ is injective. Given $w\in C^\infty(E_j)$, choose smooth sections $z_k$ with $Tz_k\to w$ in $L^2$ by density. The estimate makes $(z_k)$ a Cauchy sequence in $L^2$. Its limit solves $Tz=w$ in the distributional sense and is smooth by elliptic regularity.
\end{proof}

We abbreviate $PI$ to $P$ in operator sums. The bounds in \eqref{base} give the nonnegative quadratic form
\begin{equation}\label{defect}
\Gamma_j:C^\infty(E_j)\to[0,\infty),\qquad \Gamma_j(y) = \ip{(A_j - \beta_j a)(\beta_j b - A_j)y}{y}.
\end{equation}
For the eigenfunction $f\in C^\infty(E_0)=C^\infty(M)$ in \eqref{scale}, define the lift of $f$ by
\begin{equation}\label{lift}
u=D_0 f=\sqrt n\,df(\xi)\in C^\infty(E_1)\subset C^\infty(SM).
\end{equation}
To recover the curvature deviation $G(f)$ in \eqref{initG} from the lift $u$, we identify the action of $A_1$ on linear harmonics.

\begin{lemma}\label{lem:first-mode}
Under the identification $v\mapsto v\cdot\xi$ of $T_pM$ with $E_1(p)$ we have $A_1=nQ$. The lift $u$ of $f$ in \eqref{lift} satisfies $H_1u=0$ and
\begin{equation}\label{firstmode}
\B_1 u=u,\qquad D_1^*D_1u=(I-A_1)u,\qquad \Gamma_1(u)=G(f).
\end{equation}
\end{lemma}

\begin{proof}
For $y_v(\xi)=v\cdot\xi$ we have $\nabla^v y_v=v-y_v\xi$. Since $J_\xi\xi=0$, the identities
\[
\int_{S_pM}\xi_i\xi_k=\frac{\delta_{ik}}n,\qquad
\int_{S_pM}J_\xi=\frac{\Ric}n
\]
give the fibre pairings
\[
\ip{y_v}{y_w}=\frac{\ip{v}{w}}n,\qquad
\ip{A_1y_v}{y_w}=\frac{n}{n-1}\int_{S_pM}\ip{J_\xi v}{w}\,d\sigma_p
=\ip{Qv}{w}.
\]
Thus $A_1y_v=y_{nQv}$. The map $v\mapsto\sqrt n\,y_v$ is isometric, so \eqref{defect} gives $\Gamma_1(u)=G(f)$ after integration over $M$.

The trace of the Hessian gives $D_0^*D_0 f=-nX_-X_+f=-\Delta f=f$. The symmetry of the Hessian makes $\nabla u$ orthogonal to the skew endomorphisms in $\Z_1$ by Lemma~\ref{lem:mixed-fibres}. Hence $H_1u=0$ and $\B_1u=D_0D_0^*u=u$. The remaining identity follows from \eqref{base}.
\end{proof}

To see why both $\Pi_{j+1}$ and $\Pi_{j-1}$ annihilate vertical gradients, we compute the divergence of fields in $\Z_k(p)$ on the sphere $S_pM$.

\begin{lemma}\label{lem:orthogonal}
On every fibre, $\Z_k(p)$ is orthogonal to all vertical gradients for every $k\ge0$. In particular, for $j\ge1$ the three subspaces
\begin{equation*}
\Z_{j+1}(p),\qquad \Z_{j-1}(p),\qquad \operatorname{im}U_j
\end{equation*}
are pairwise orthogonal in $L^2(S_pM,\xi^\perp)$.
\end{lemma}

\begin{proof}
Let $z\in\Z_k(p)$. By homogeneity, $\xi\cdot z=0$ on $T_pM$. The components of $z$ are harmonic, so
\[
0=\Delta_\xi(\xi_i z_i)=2\partial_i z_i .
\]
Euler's identity gives $\xi_i\partial_i z=kz$, and the spherical divergence is therefore
\[
\operatorname{div}^v z=(\delta_{i\ell}-\xi_i\xi_\ell)\partial_i z_\ell
=\partial_i z_i-k\xi\cdot z=0.
\]
For any $q\in C^\infty(S_pM)$, integration by parts gives
$\ip{z}{\nabla^v q}=-\ip{\operatorname{div}^v z}{q}=0$.
Taking $q\in E_j(p)$ and $k=j\pm1$ proves orthogonality to $\operatorname{im}U_j$ by \eqref{jacobiop}. The components of the other two spaces have distinct harmonic degrees and hence are orthogonal.
\end{proof}

We compare the mixed derivatives in adjacent degrees using two projections of $J_\xi U_j$. For $j\ge1$ set
\begin{equation}\label{modes}
f_j^\pm=-\beta_j\Pi_{j\pm1}J_\xi U_j:
 C^\infty(E_j)\longrightarrow C^\infty(\Z_{j\pm1}).
\end{equation}
We use the orthogonality in Lemma \ref{lem:orthogonal} to bound $\N{f_j^+y}+\N{f_j^-y}$ in terms of $\Gamma_j(y)$.

\begin{lemma}\label{lem:defect}
For $j\ge1$, recall from \eqref{beta} that $\eps_j=\beta_j(b-a)=(n+2j-2)(b-a)$. Then for every $y\in C^\infty(E_j)$ we have
\begin{equation}\label{def}
\N{f_j^+ y} + \N{f_j^- y} \le \Gamma_j(y)
\le \frac14\eps_j^2\N{y}.
\end{equation}
\end{lemma}

\begin{proof}
Write $U=U_j$, $J=J_\xi$ and $\beta=\beta_j$. Since $U$ is an isometry, $UU^*$ is the orthogonal projection onto $\operatorname{im}U$. Expanding \eqref{defect} gives
\begin{align*}
\beta^{-2}\Gamma_j(y)
&=(a+b)\ip{JUy}{Uy}-ab\N{Uy}-\N{U^*JUy}\\
&=\ip{(J-aI)(bI-J)Uy}{Uy}+\N{(I-UU^*)JUy}.
\end{align*}
The last step uses $\N{U^*JUy}=\N{UU^*JUy}$. The first term is nonnegative since $aI\le J\le bI$ on $\xi^\perp$. By Lemma~\ref{lem:orthogonal},
\begin{equation*}
	\N{(I-UU^*)JUy}\ge\N{\Pi_{j+1}JUy}+\N{\Pi_{j-1}JUy}.
\end{equation*}
Multiplying by $\beta^2$ gives the lower bound by \eqref{modes}. For the upper bound, complete the square in the self-adjoint operator $A_j$ to obtain
\begin{equation*}
	\Gamma_j(y)=\frac{\eps_j^2}{4}\N{y}-\left\|\left(A_j-\frac{\beta(a+b)}2 I\right)y\right\|^2.\qedhere
\end{equation*}
\end{proof}

For the next lemma assume $n\ge3$. To move derivatives between these components, define for $j\ge1$
\begin{equation}\label{mixedweights}
\begin{aligned}
d_j&=\frac{\beta_j\beta_{j+1}}{(j+2)(n+j-3)},&
w_j&=\frac{\beta_{j+1}j(n+j-3)}{\beta_j(j+2)(n+j-1)},\\
r_j^+&=\frac{d_j}{\beta_j},&
r_j^-&=\frac{d_{j-1}}{\beta_j}\quad(j\ge2).
\end{aligned}
\end{equation}
On the mixed components we use
\begin{equation}\label{PQ}
\begin{aligned}
\PP_j&=\sqrt{d_j}\,\Pi_{j+1}X:C^\infty(\Z_j)\longrightarrow C^\infty(\Z_{j+1}) &&(j\ge1),\\
\QQ_j&=-\PP_{j-1}^*:C^\infty(\Z_j)\longrightarrow C^\infty(\Z_{j-1}) &&(j\ge2).
\end{aligned}
\end{equation}
The curvature terms $f_j^\pm y$ in \eqref{modes} appear when we commute the mixed derivative with the operators that raise and lower the degree.

\begin{lemma}\label{lem:commute}
Let $n\ge3$ and $y\in C^\infty(E_j)$. In the indicated degrees we have
\begin{equation}\label{comm}
\begin{aligned}
H_{j+1}D_j y &= \sqrt{w_j}\big(\PP_j H_j y + \sqrt{r_j^+}\,f_j^+ y\big) && (j \ge 1), \\
\QQ_j H_j y &= -\sqrt{w_{j-1}}\,H_{j-1}D_{j-1}^* y - \sqrt{r_j^-}\,f_j^- y && (j \ge 2).
\end{aligned}
\end{equation}
\end{lemma}

\begin{proof}
Since $X^*=-X$ on sections of $\pi^*TM$, \eqref{PQ} gives $\QQ_j=\sqrt{d_{j-1}}\Pi_{j-1}X$ on $\Z_j$ for $j\ge2$. From the definitions in \eqref{derivatives} and the commutator in the proof of Lemma~\ref{lem:rotation} we obtain
\[
X\nabla^v y=\nabla^v Xy-\nabla^\perp y,\qquad
\nabla^\perp Xy-X\nabla^\perp y=-J_\xi\nabla^v y .
\]
Indeed, the $i$-th component of the second commutator is $\xi_k[\nabla_i,\nabla_k]y$. By \eqref{decomp},
\[
\nabla^\perp y = \Pi_j\nabla y + \frac{\nabla^v X_+ y}{j+1} - a_j\nabla^v X_- y.
\]
The projection $\Pi_m$ annihilates radial fields by \eqref{fibre} and vertical gradients by Lemma~\ref{lem:orthogonal}. Thus $\Pi_m X\nabla^v X_\pm y=-\Pi_m\nabla X_\pm y$, which vanishes unless $m=j\pm1$. Projecting the second commutator gives
\begin{align*}
\frac{j+2}{j+1}\Pi_{j+1}\nabla X_+ y &= \Pi_{j+1}(X\Pi_j\nabla y - J_\xi\nabla^v y) && (j \ge 1), \\
\frac{n+j-4}{n+j-3}\Pi_{j-1}\nabla X_- y &= \Pi_{j-1}(X\Pi_j\nabla y - J_\xi\nabla^v y) && (j \ge 2).
\end{align*}
The constants in \eqref{DH} and \eqref{mixedweights} satisfy
\begin{align*}
h_{j+1} d_j^0\frac{j+1}{j+2} &= h_j\sqrt{w_j d_j}\qquad(j\ge1), \\
h_j\sqrt{d_{j-1}}\,\frac{n+j-4}{n+j-3} &= \sqrt{w_{j-1}}\,h_{j-1} d_{j-1}^0\qquad(j\ge2).
\end{align*}
Multiply the first projected equation by $h_{j+1}d_j^0(j+1)/(j+2)$ and solve the second for $\Pi_{j-1}X\Pi_j\nabla y$. Substituting $D_{j-1}^*=-d_{j-1}^0 X_-$ and $f_j^\pm=-\sqrt{\beta_j}h_j\Pi_{j\pm1}J_\xi\nabla^v$ gives \eqref{comm}.
\end{proof}

For the comparison in Section~\ref{sec:chain}, we write the commutation formulas in a form that also holds on surfaces. Set
\begin{equation}\label{alpha}
\alpha_j=\frac{j(n+j-3)}{\beta_j},\qquad
1+\alpha_{j+1}=\frac{(j+2)(n+j-1)}{\beta_{j+1}}\qquad(j\ge1).
\end{equation}

\begin{corollary}\label{cor:comm-all}
For $n\ge2$, $j\ge1$, $y\in C^\infty(E_j)$ and $z\in C^\infty(E_{j+1})$, we have
\begin{equation}\label{comm-all}
\begin{aligned}
(1+\alpha_{j+1})H_{j+1}D_j y
&=\sqrt{\mu_j}\,\Pi_{j+1}XH_j y+\sqrt{\frac{\mu_j}{\beta_j}}\,f_j^+y,\\
-\sqrt{\mu_j}\,\Pi_j XH_{j+1}z
&=\alpha_j H_j D_j^*z+\sqrt{\frac{\mu_j}{\beta_{j+1}}}\,f_{j+1}^-z .
\end{aligned}
\end{equation}
\end{corollary}

\begin{proof}
For $n\ge3$, the definitions in \eqref{mixedweights} and \eqref{alpha} give
\[
(1+\alpha_{j+1})\sqrt{w_jd_j}=\sqrt{\mu_j},\qquad
\sqrt{\frac{\mu_j w_j}{d_j}}=\alpha_j.
\]
Multiply the first identity in \eqref{comm} by $1+\alpha_{j+1}$ and the second, with $j$ replaced by $j+1$ and $y$ by $z$, by $-\sqrt{\mu_j/d_j}$. Substituting \eqref{PQ} and using $\QQ_{j+1}=\sqrt{d_j}\Pi_jX$ gives \eqref{comm-all}. For $n=2$, the Jacobi operator is scalar on $\xi^\perp$ at each point, so $f_j^\pm=0$ by \eqref{modes} and Lemma~\ref{lem:orthogonal}. By \eqref{circle}, $\Pi_{j+1}=0$ and $H_{j+1}=0$ for $j\ge1$. Moreover, $\alpha_j H_j=0$ since $\alpha_1=0$ and $H_j=0$ for $j\ge2$. Thus both identities hold.
\end{proof}

\section{The connection Laplacian and the energy chain}\label{sec:chain}

We now prove Proposition~\ref{prop:vanish} under the normalization \eqref{scale}. To motivate the quadratic forms we compare, examine first a metric of constant sectional curvature $\kappa$. Starting from the lift $u = D_0 f$ in \eqref{lift}, set $u_1 = u$ and $u_{j+1} = D_j u_j$ for $j \ge 1$.

\begin{lemma}\label{lem:model}
In constant curvature $\kappa$, for every $j \ge 1$ we have $H_j u_j = 0$,
\begin{equation}\label{model}
\begin{aligned}
\B_j u_j &= (1 - \mu_{j-1}\kappa)u_j, \\
D_j^* D_j u_j &= (1 - \mu_j\kappa)u_j,
\end{aligned}
\end{equation}
and $\N{u_{j+1}} = (1 - \mu_j\kappa)\N{u_j}$.
\end{lemma}

\begin{proof}
In constant curvature $\kappa$, $J_\xi = \kappa I$ on $\xi^\perp$, so \eqref{jacobiop} gives $A_j = \beta_j\kappa I$. By \eqref{modes} and Lemma~\ref{lem:orthogonal}, $f_j^\pm = 0$. Lemma~\ref{lem:first-mode} gives $H_1 u_1 = 0$ and $\B_1 u_1 = u_1$. The first identity in \eqref{comm-all} then gives $H_{j+1} u_{j+1} = 0$ whenever $H_j u_j = 0$. Whenever $\B_j u_j = \nu u_j$, applying \eqref{base} first on $E_j$ and then on $E_{j+1}$ yields $D_j^* D_j u_j = (\nu - \beta_j\kappa)u_j$ and $\B_{j+1} u_{j+1} = D_j(D_j^* D_j u_j) = (\nu - \beta_j\kappa)u_{j+1}$. Since $\mu_0 = 0$ and $\beta_j = \mu_j - \mu_{j-1}$, induction gives \eqref{model}, and pairing the second identity with $u_j$ yields the norm formula.
\end{proof}

For $j \ge 0$, define the affine function $k_j$ and the width $\ell_j$ of $[k_j(b), k_j(a)]$ by
\begin{equation}\label{st}
\begin{aligned}
k_j(\kappa) &= 1 - \mu_j\kappa, \\
\ell_j &= k_j(a) - k_j(b) = \mu_j(b - a).
\end{aligned}
\end{equation}
At the two curvature endpoints $b = 1/\mu_r$ and $a = 1/\mu_{r+1}$, we have $k_r(b) = k_{r+1}(a) = 0$. By \eqref{beta}, the widths satisfy $\ell_1 = \eps_1$ and $\ell_j - \ell_{j-1} = \eps_j$ for $j \ge 2$. Since $k_{j-1}(\kappa) = k_j(\kappa) + \beta_j\kappa$, the endpoints shift across consecutive degrees by $k_{j-1}(b) = k_j(b) + \beta_j b$ and $k_{j-1}(a) = k_j(a) + \beta_j a$, matching the operator bounds in \eqref{base}.

For $j \ge 1$, set
\begin{equation}\label{operators-KS}
\begin{aligned}
K_j &= D_j^* D_j \colon C^\infty(E_j) \longrightarrow C^\infty(E_j), \\
S_j &= D_{j-1} D_{j-1}^* \colon C^\infty(E_j) \longrightarrow C^\infty(E_j).
\end{aligned}
\end{equation}
By \eqref{base} and \eqref{operators-KS},
\begin{equation}\label{two-orders}
\begin{aligned}
S_j &= K_j + A_j - H_j^* H_j, \\
D_j K_j &= S_{j+1} D_j.
\end{aligned}
\end{equation}

\begin{remark}\label{rem:spectra}
For every $j \ge 1$, $K_j$ and $S_{j+1}$ have the same positive eigenvalues with the same multiplicities. For $\nu > 0$, the map $D_j$ identifies their $\nu$-eigenspaces, with inverse $\nu^{-1}D_j^*$. On a surface, \eqref{circle} and \eqref{base} give $\B_{j+1} = S_{j+1} \ge \beta_{j+1}a I$, so these are all the eigenvalues of $\B_{j+1}$. If the surface has constant curvature $\kappa > 0$, they are $(\mu_m - \mu_j)\kappa$ for $m \ge j+1$.

For $n \ge 3$ and constant curvature $\kappa > 0$, the positive eigenvalues of $K_j$ on $\ker H_j$ coincide with those of $S_{j+1}$ and $\B_{j+1}$ on $\ker H_{j+1}$. They are
\[
\nu_0 - \mu_j\kappa \qquad \big(\nu_0 \in \operatorname{Spec}(-\Delta_{\widehat g}),\; \nu_0 > \mu_j\kappa\big),
\]
with the same multiplicities as the corresponding $\nu_0$. On the round sphere, these values are $(\mu_m - \mu_j)\kappa$ for $m \ge j+1$.
\end{remark}

To compare consecutive intervals $[k_j(b), k_j(a)]$, we normalize the quadratic polynomial $p_j$ with roots $k_j(b), k_j(a)$ to have slopes $-1$ and $1$ at the respective endpoints. For a formally self-adjoint operator $L$ on a bundle $E$ over $M$ and a smooth section $y \in C^\infty(E)$, let $q_j(L,y)$ denote the quadratic form of $p_j(L)$ evaluated at $y$. Thus for $j \ge 1$ we have
\begin{equation}\label{polynomial}
\begin{aligned}
p_j(\nu)&=\frac{\big(\nu-k_j(b)\big)\big(\nu-k_j(a)\big)}{\ell_j},\\
q_j(L,y)&=\ip{p_j(L)y}{y}=\frac{\ip{(L-k_j(b))y}{(L-k_j(a))y}}{\ell_j},
\end{aligned}
\end{equation}
where the subscript $j$ specifies the roots of the polynomial, independently of the bundle on which $L$ acts. At degree one, $K_1 u = (I - A_1)u$ by \eqref{firstmode}. Since $\mu_1 = \beta_1$ and $\Gamma_1(u)=G(f)$, \eqref{defect} yields
\begin{equation}\label{target}
q_1(K_1, u) = \frac{\ip{(\beta_1 b - A_1)u}{(\beta_1 a - A_1)u}}{\ell_1} = -\frac{\Gamma_1(u)}{\ell_1} = -\frac{G(f)}{\ell_1}.
\end{equation}
Thus $q_1(K_1,u)\ge0$ would force $G(f)=0$. In fact, since $G(f)\ge0$, even the weaker bound $\ell_1q_1(K_1,u)\ge-\tfrac56\Gamma_1(u)$ suffices.

On surfaces, \eqref{circle} eliminates $H_j$ for all $j \ge 2$, leaving $S_j = K_j + A_j$. A direct min--max argument then excludes from $\operatorname{Spec}(K_j)$ the interval $(k_j(b), k_j(a))$ on which $p_j$ is negative.

\begin{lemma}\label{lem:surface}
If $n = 2$, then $\operatorname{Spec}(K_j) \cap \big(k_j(b), k_j(a)\big) = \varnothing$ for every $1 \le j \le r$. In particular, $q_1(K_1, u) \ge 0$.
\end{lemma}

\begin{proof}
By the symbol calculation in the proof of Lemma~\ref{lem:density}, $K_j$ is elliptic for every $j \ge 1$. We use its nonnegative self-adjoint realization in $L^2(E_j)$. For $j \ge 2$, \eqref{circle} gives $S_j = K_j + A_j$, which is therefore elliptic on the same form domain $H^1(E_j)$ as $K_j$. Both operators have discrete spectra consisting of eigenvalues with smooth eigensections, and by Remark~\ref{rem:spectra}, $K_j$ and $S_{j+1}$ share the same positive eigenvalues.

At the top degree $j = r$, we have $k_r(b) = 0$, $k_r(a) = 1 - \mu_r a = \beta_{r+1} a$, and $S_{r+1} = K_{r+1} + A_{r+1} \ge \beta_{r+1} a I = k_r(a) I$ by \eqref{base}. Every positive eigenvalue of $K_r$ is also an eigenvalue of $S_{r+1}$ and hence at least $k_r(a)$, giving $\operatorname{Spec}(K_r) \cap \big(k_r(b), k_r(a)\big) = \varnothing$. This already resolves $r = 1$.

If $r \ge 2$ and $\operatorname{Spec}(K_j) \cap \big(k_j(b), k_j(a)\big) = \varnothing$ for some $2 \le j \le r$, list the eigenvalues $\nu_i(K_j)$ and $\nu_i(S_j)$ in nondecreasing order with multiplicities. Because $K_j + \beta_j a I \le S_j \le K_j + \beta_j b I$, the min--max principle gives $\nu_i(K_j) + \beta_j a \le \nu_i(S_j) \le \nu_i(K_j) + \beta_j b$ for every $i$. Since $\nu_i(K_j) \notin \big(k_j(b), k_j(a)\big)$, either $\nu_i(K_j) \le k_j(b)$ (whence $\nu_i(S_j) \le k_j(b) + \beta_j b = k_{j-1}(b)$) or $\nu_i(K_j) \ge k_j(a)$ (whence $\nu_i(S_j) \ge k_j(a) + \beta_j a = k_{j-1}(a)$). Thus $\operatorname{Spec}(S_j) \cap \big(k_{j-1}(b), k_{j-1}(a)\big) = \varnothing$. Because $k_{j-1}(b) > 0$, every eigenvalue of $K_{j-1}$ in $\big(k_{j-1}(b), k_{j-1}(a)\big)$ is positive and hence lies in $\operatorname{Spec}(S_j)$, so $\operatorname{Spec}(K_{j-1}) \cap \big(k_{j-1}(b), k_{j-1}(a)\big) = \varnothing$. Descending to $j = 1$ gives $p_1(K_1) \ge 0$ by the spectral theorem, whence $q_1(K_1, u) = \ip{p_1(K_1)u}{u} \ge 0$.
\end{proof}

For $n=2$, Lemma~\ref{lem:surface} and \eqref{target} already give $G(f)=0$. In higher dimensions, the negative term $-H_j^* H_j$ in \eqref{two-orders} prevents a direct lower comparison between $S_j$ and $K_j$. To incorporate the mixed derivative with a positive sign, we turn to the nonnegative horizontal connection Laplacian $\nabla^*\nabla$ on $E_j$. By Corollary~\ref{cor:comm-all}, the argument below applies in every dimension $n\ge2$.

\begin{lemma}\label{lem:connection}
For $j\ge1$, the following identity holds on $C^\infty(E_j)$ with $\alpha_j$ as in \eqref{alpha}.
\begin{equation}\label{connection}
\nabla^*\nabla = D_j^* D_j + \frac{j}{\beta_j}A_j + \alpha_j H_j^* H_j.
\end{equation}
\end{lemma}

\begin{proof}
Applying \eqref{decomp} to $W = \nabla y$ and using \eqref{harmonicX}, \eqref{DH} and Lemma~\ref{lem:adjoint} gives
\[
\N{\nabla y} = \frac{n+j-2}{\beta_j}\N{D_j y} + \frac{j}{\beta_j}\N{D_{j-1}^* y} + \frac{j(n+j-2)}{\beta_j}\N{H_j y},
\]
since the first two coefficients are $\beta_{j+1}/((j+1)(d_j^0)^2)$ and $m_j/(d_{j-1}^0)^2$ (the latter equaling $1/n$ at $j = 1$). Inserting $\N{D_{j-1}^* y} = \N{D_j y} + \ip{A_j y}{y} - \N{H_j y}$ from \eqref{base} and polarizing yields \eqref{connection}.
\end{proof}

In constant curvature $\kappa$, Lemmas~\ref{lem:model} and \ref{lem:connection} give $\nabla^*\nabla u_j = \big(1 - j(n+j-2)\kappa\big)u_j$. Subtracting $\frac{j}{\beta_j}A_j$ restores the factor $1 - \mu_j\kappa$ in \eqref{model} while keeping the mixed term nonnegative. We therefore set
\begin{equation}\label{principal}
P_j = \nabla^*\nabla - \frac{j}{\beta_j}A_j = K_j + \alpha_j H_j^* H_j \colon C^\infty(E_j) \longrightarrow C^\infty(E_j),
\end{equation}
so that adding $A_j$ and using \eqref{base} gives
\begin{equation}\label{reverse}
P_j + A_j = \B_j + \alpha_j H_j^* H_j = S_j + (1 + \alpha_j)H_j^* H_j.
\end{equation}
For later use, \eqref{alpha} gives
\begin{equation}\label{alpha-bound}
\alpha_j=\frac{j-1}{2}+\frac{(j+1)(n-2)}{2\beta_j}\ge\frac12\qquad(j\ge2).
\end{equation}
We now compare a section $x \in C^\infty(E_{j-1})$ with a section $y \in C^\infty(E_j)$ across a single step $2 \le j \le r$ via three comparisons:
\[
q_{j-1}(K_{j-1}, x) \;\longrightarrow\; q_{j-1}(P_j + A_j, y) \;\longrightarrow\; q_j(P_j, y) \;\longrightarrow\; q_j(K_j, y).
\]
To motivate the first comparison, suppose $S_j y = \nu y$ with $\nu > 0$. By Remark~\ref{rem:spectra}, $D_{j-1}^* y$ lies in the $\nu$-eigenspace of $K_{j-1}$. Since $\N{D_{j-1}^* y} = \ip{S_j y}{y} = \nu\N{y}$, setting $x = D_{j-1}^* y/\sqrt{\nu}$ gives
\[
K_{j-1}x = \nu x, \qquad \norm{x} = \norm{y}, \qquad D_{j-1}x = \sqrt{\nu}\,y.
\]
On the constant-curvature model sections $y = u_j$ of Lemma~\ref{lem:model}, we have $H_j y = 0$ and therefore $(P_j + A_j)y = S_j y = \nu y$ with $\nu = k_{j-1}(b)$ or $\nu = k_{j-1}(a)$. In general, to interpolate $\sqrt{\nu}$ across $[k_{j-1}(b), k_{j-1}(a)]$ using only a linear operator, define the affine chord function
\begin{equation}\label{chord}
\begin{aligned}
\rho_j &= \sqrt{k_{j-1}(b)} + \sqrt{k_{j-1}(a)}, \\
F_j(\nu) &= \frac{\nu + \sqrt{k_{j-1}(b)\,k_{j-1}(a)}}{\rho_j},
\end{aligned}
\end{equation}
which equals $\sqrt{\nu}$ at $\nu = k_{j-1}(b), k_{j-1}(a)$. Because $F_j(\nu)^2 - \nu$ vanishes at both endpoints and has leading coefficient $1/\rho_j^2$, we have the exact factorization
\begin{equation}\label{factor}
\ell_{j-1} p_{j-1}(\nu) = \rho_j^2\big(F_j(\nu)^2 - \nu\big).
\end{equation}
Given $x \in C^\infty(E_{j-1})$, put $w = D_{j-1} x$. Since $k_{j-1}(b), k_{j-1}(a) > 0$ and $\alpha_j > 0$, \eqref{reverse} gives $\rho_j F_j(P_j + A_j) = \B_j + \alpha_j H_j^* H_j + \sqrt{k_{j-1}(b)\,k_{j-1}(a)}$, so Lemma~\ref{lem:density} produces a unique smooth solution $y \in C^\infty(E_j)$ of
\begin{equation}\label{step}
F_j(P_j + A_j)y = D_{j-1} x = w.
\end{equation}
The factorization \eqref{factor} allows us to compare the two quadratic forms by completing a square.

\begin{lemma}\label{lem:transfer}
Let $2 \le j \le r$, $x \in C^\infty(E_{j-1})$, $w = D_{j-1} x$, and let $y \in C^\infty(E_j)$ be the unique solution of \eqref{step}. Then
\begin{equation}\label{transfer}
q_{j-1}(K_{j-1}, x) + \frac{1 + \alpha_j}{\ell_{j-1}}\N{H_j w} \ge q_{j-1}(P_j + A_j, y) + \frac{1 + \alpha_j}{\ell_{j-1}}\N{\rho_j H_j y - H_j w}.
\end{equation}
\end{lemma}

\begin{proof}
By \eqref{factor} and \eqref{step},
\begin{align*}
\frac{\ell_{j-1}}{\rho_j^2}q_{j-1}(K_{j-1}, x) &= \N{F_j(K_{j-1})x} - \N{w}, \\
\frac{\ell_{j-1}}{\rho_j^2}q_{j-1}(P_j + A_j, y) &= \N{w} - \ip{(P_j + A_j)y}{y}.
\end{align*}
Since $F_j$ is affine with slope $1/\rho_j$, \eqref{two-orders}, \eqref{reverse}, and \eqref{step} give $D_{j-1} F_j(K_{j-1}) = F_j(S_j)D_{j-1}$ and
\[
\ip{F_j(K_{j-1})x}{D_{j-1}^* y} = \ip{w}{F_j(S_j)y} = \N{w} - \frac{1 + \alpha_j}{\rho_j}\ip{H_j w}{H_j y}.
\]
Moreover, $\N{D_{j-1}^* y} = \ip{S_j y}{y} = \ip{(P_j + A_j)y}{y} - (1 + \alpha_j)\N{H_j y}$. Subtracting the two lines above and expanding $\rho_j^2\N{F_j(K_{j-1})x - D_{j-1}^* y}$ yields the exact identity
\begin{align*}
&\hspace{1.3em}\ell_{j-1}\big(q_{j-1}(K_{j-1}, x) - q_{j-1}(P_j + A_j, y)\big) \\
& = \rho_j^2\N{F_j(K_{j-1})x - D_{j-1}^* y} + (1 + \alpha_j)\big(\N{\rho_j H_j y - H_j w} - \N{H_j w}\big).
\end{align*}
Dropping the first square and dividing by $\ell_{j-1}$ proves \eqref{transfer}.
\end{proof}

To compare the two degrees, we separate the two endpoint contributions to $F_j$. Fix $2\le j\le r$. For $y\in C^\infty(E_j)$, apply the affine interpolation weights on $[k_{j-1}(b),k_{j-1}(a)]$ to $P_j+A_j$ and set
\begin{equation}\label{pieces}
y_a=\frac{(P_j+A_j-k_{j-1}(b))y}{\ell_{j-1}},\qquad
y_b=\frac{(k_{j-1}(a)-P_j-A_j)y}{\ell_{j-1}} .
\end{equation}
By \eqref{pieces} and the endpoint values of $F_j$ in \eqref{chord},
\begin{equation}\label{piece-weights}
y=y_a+y_b,\qquad w=F_j(P_j+A_j)y
=\sqrt{k_{j-1}(a)}\,y_a+\sqrt{k_{j-1}(b)}\,y_b .
\end{equation}
The two curvature bounds in \eqref{base} give the commuting nonnegative endomorphisms
\[
C_{j,a}=A_j-\beta_j a I,\qquad C_{j,b}=\beta_j b I-A_j.
\]
Their sum is $\eps_j I$, and their product gives $\Gamma_j(y)=\ip{C_{j,a}C_{j,b} y}{y}$. These two identities allow us to control both projections in \eqref{def}, one applied to $y$ and the other to $w$.

\begin{lemma}\label{lem:shift}
For $2\le j\le r$ and $y,w$ as in \eqref{piece-weights},
\begin{equation}\label{retained}
q_{j-1}(P_j+A_j,y)\ge q_j(P_j,y)
+\frac{5}{6\eps_j}\N{f_j^+y}+\frac{1}{\eps_j}\N{f_j^-w}.
\end{equation}
\end{lemma}

\begin{proof}
Using $k_{j-1}(\kappa)=k_j(\kappa)+\beta_j \kappa$ for $\kappa=a,b$, we have
\[
(P_j-k_j(b))y=\ell_{j-1}y_a+C_{j,b} y,\qquad
(k_j(a)-P_j)y=\ell_{j-1}y_b+C_{j,a} y .
\]
The negative of their inner product is $\ell_j q_j(P_j,y)$, while $q_{j-1}(P_j+A_j,y)=-\ell_{j-1}\ip{y_a}{y_b}$. Expanding the product, the cross term $\ell_{j-1}\ip{y_a}{(C_{j,a}+C_{j,b})y_b}$ cancels with the change in width, since $\ell_j-\ell_{j-1}=\eps_j$. This gives
\begin{equation}\label{split}
\ell_j\big(q_{j-1}(P_j+A_j,y)-q_j(P_j,y)\big)=\Gamma_j(y)+\ell_{j-1}\big(\ip{C_{j,a} y_a}{y_a}+\ip{C_{j,b} y_b}{y_b}\big).
\end{equation}
The last two terms control both the sum and the difference of $y_a,y_b$. Indeed, expanding the square and using $C_{j,a}+C_{j,b}=\eps_j I$ gives
\begin{equation}\label{bothsigns}
\eps_j\big(\ip{C_{j,a} y_a}{y_a}+\ip{C_{j,b} y_b}{y_b}\big)
=\Gamma_j(y_a\pm y_b)+\N{C_{j,a} y_a\mp C_{j,b} y_b}.
\end{equation}
The sum is $y$. To see how much of the difference is needed, rewrite \eqref{piece-weights} as
\begin{equation}\label{average}
\frac{w}{\sqrt{k_{j-1}(a)}}=(1-\vartheta_j)y+\vartheta_j(y_a-y_b),\qquad
\vartheta_j=\frac12\left(1-\sqrt{\frac{k_{j-1}(b)}{k_{j-1}(a)}}\right).
\end{equation}
We claim that $\vartheta_j<1/6<\ell_{j-1}/\ell_j$. Indeed, $\mu_{i-1}/\mu_i=(1-1/i)(1-1/(n+i-1))$ increases with $i$, so $\beta_i/\mu_i$ decreases. Hence
\begin{equation}\label{width}
\ell_{j-1}\le\ell_r=\frac{\beta_{r+1}}{\mu_{r+1}}\le\frac{\beta_j}{\mu_j}
=\frac{\eps_j}{\ell_j}=1-\frac{\mu_{j-1}}{\mu_j}\le k_{j-1}(b).
\end{equation}
Thus $k_{j-1}(a)=k_{j-1}(b)+\ell_{j-1}\le 2k_{j-1}(b)$, which gives
\begin{equation}\label{weight}
0\le\vartheta_j\le\frac{1-1/\sqrt2}{2}<\frac16
<\frac{n}{2(n+1)}\le\frac{\mu_{j-1}}{\mu_j}=\frac{\ell_{j-1}}{\ell_j}.
\end{equation}
Multiply \eqref{split} by $\eps_j/\ell_j$. The expression on the left of \eqref{bothsigns} now has coefficient $\ell_{j-1}/\ell_j$. By \eqref{weight}, we can use the difference in \eqref{bothsigns} with weight $\vartheta_j$ and the sum with weight $\ell_{j-1}/\ell_j-\vartheta_j$. Together with the term $(\eps_j/\ell_j)\Gamma_j(y)$ and Lemma~\ref{lem:defect}, this gives
\begin{equation*}
\eps_j\big(q_{j-1}(P_j+A_j,y)-q_j(P_j,y)\big)\ge(1-\vartheta_j)\Gamma_j(y)+\vartheta_j\Gamma_j(y_a-y_b)\ge(1-\vartheta_j)\N{f_j^+y}+\frac{\N{f_j^-w}}{k_{j-1}(a)}.
\end{equation*}
Indeed, applying $f_j^-$ to \eqref{average} and using convexity of the squared norm gives
\[
\frac{\N{f_j^-w}}{k_{j-1}(a)}\le
(1-\vartheta_j)\N{f_j^-y}+\vartheta_j\N{f_j^-(y_a-y_b)} .
\]
Since $k_{j-1}(a)<1$ and $1-\vartheta_j>5/6$, we obtain \eqref{retained}.
\end{proof}

To see what we need from the third comparison, we first combine Lemmas~\ref{lem:transfer} and~\ref{lem:shift}. For $2 \le j \le r$, take $x$, $y$ and $w = D_{j-1}x$ as in \eqref{step}. Substituting \eqref{retained} into \eqref{transfer} and moving the term involving $f_j^-w$ to the left gives
\begin{equation}\label{first-two}
\begin{aligned}
&\hspace{1.3em}q_{j-1}(K_{j-1},x)+\frac{1+\alpha_j}{\ell_{j-1}}\N{H_j w} - \frac{\N{f_j^-w}}{\eps_j} \\
&\ge q_j(P_j,y) + \frac{5}{6\eps_j}\N{f_j^+y}+ \frac{1+\alpha_j}{\ell_{j-1}}\N{\rho_j H_jy-H_j w}.
\end{aligned}
\end{equation}
At the next step, $y$ replaces $x$ and $D_j y$ replaces $w$. To iterate \eqref{first-two}, we therefore want the sum of the first two terms on the right to reproduce the three terms on the left one degree higher. We seek a lower bound of the form
\[
q_j(K_j,y) + c_{j+1}\frac{\N{H_{j+1}D_j y}}{\ell_j}
- \frac{\N{f_{j+1}^-D_j y}}{\eps_{j+1}},
\]
allowing for a loss proportional to $\N{H_j y}$ since $P_j-K_j=\alpha_j H_j^*H_j$ by \eqref{principal}.

We leave the middle coefficient free so that we can absorb this loss. Indeed, if $c_j>1+\alpha_j$, increasing the coefficient on the left of \eqref{first-two} from $1+\alpha_j$ to $c_j$ adds $(c_j-1-\alpha_j)\N{H_j w}/\ell_{j-1}$ to the right. The two squares can then control $\N{H_j y}$ because
\[
(\rho_j H_j y - H_j w) + H_j w = \rho_j H_j y.
\]
To determine $c_{j+1}$, we expand $q_j(P_j,y)$ for an arbitrary $y \in C^\infty(E_j)$. We include $j=1$ since we will also need the estimate at the start of the chain. For $1\le j\le r$, substituting $P_j=K_j+\alpha_j H_j^*H_j$ into \eqref{polynomial} gives
\begin{equation}\label{expand}
\begin{aligned}
q_j(P_j, y) &= q_j(K_j, y) + \frac{2\alpha_j}{\ell_j}\ip{K_j y}{H_j^* H_j y} \\
&\quad - \frac{\alpha_j\big(k_j(a) + k_j(b)\big)}{\ell_j}\N{H_j y} + \frac{\alpha_j^2}{\ell_j}\N{H_j^* H_j y}.
\end{aligned}
\end{equation}
Pairing the two identities in Corollary~\ref{cor:comm-all} shows how $H_{j+1}D_j y$ and $f_{j+1}^-D_j y$ arise from the cross term in \eqref{expand}.

\begin{lemma}\label{lem:return}
For $1 \le j \le r$ and $y \in C^\infty(E_j)$,
\begin{equation}\label{mixed-pairing}
\begin{aligned}
\frac{\alpha_j}{\ell_j}\ip{K_j y}{H_j^* H_j y}
&= \frac{1+\alpha_{j+1}}{\ell_j}\N{H_{j+1}D_j y} \\
&\quad - \frac{\ip{f_j^+ y}{H_{j+1} D_j y}}{\sqrt{\ell_j\eps_j}}
- \frac{\ip{H_j y}{f_{j+1}^- D_j y}}{\sqrt{\ell_j\eps_{j+1}}}.
\end{aligned}
\end{equation}
\end{lemma}

\begin{proof}
Pair the first identity of \eqref{comm-all} with $H_{j+1}D_jy$. By $X^*=-X$ and the second identity with $z=D_jy$,
\begin{align*}
\sqrt{\mu_j}\ip{\Pi_{j+1}XH_jy}{H_{j+1}D_jy}
&=-\sqrt{\mu_j}\ip{H_jy}{\Pi_jXH_{j+1}D_jy}\\
&=\alpha_j\ip{H_jy}{H_jK_jy}
+\sqrt{\frac{\mu_j}{\beta_{j+1}}}\ip{H_jy}{f_{j+1}^-D_jy}.
\end{align*}
Substitute this into the pairing and divide by $\ell_j$. Since $\mu_j/\beta_i=\ell_j/\eps_i$ for $i=j,j+1$, we obtain \eqref{mixed-pairing}.
\end{proof}

By Lemma~\ref{lem:return}, the cross term in \eqref{expand} contributes $2(1+\alpha_{j+1})\N{H_{j+1}D_j y}/\ell_j$ and two inner products. The first pairs $f_j^+ y$ with $H_{j+1}D_j y$. Combining it with the positive term suggested by \eqref{first-two} gives
\[
\frac{5}{6\eps_j}\N{f_j^+ y} - \frac{2\ip{f_j^+ y}{H_{j+1}D_j y}}{\sqrt{\ell_j\eps_j}}= \left\|\sqrt{\frac{5}{6\eps_j}}\,f_j^+ y - \sqrt{\frac{6}{5\ell_j}}\,H_{j+1}D_j y\right\|^2
- \frac{6}{5\ell_j}\N{H_{j+1}D_j y}.
\]
The coefficient of $\N{H_{j+1}D_j y}/\ell_j$ that remains is therefore
\[
c_{j+1} = 2(1+\alpha_{j+1}) - \frac65 = 2\alpha_{j+1}+\frac45.
\]
The second inner product pairs $H_j y$ with $f_{j+1}^-D_j y$. Completing the square produces the negative term needed at the next step,
\[
-\frac{2\ip{H_j y}{f_{j+1}^-D_j y}}{\sqrt{\ell_j\eps_{j+1}}}= \left\|\frac{H_j y}{\sqrt{\ell_j}}-\frac{f_{j+1}^-D_j y}{\sqrt{\eps_{j+1}}}\right\|^2
- \frac{\N{f_{j+1}^-D_j y}}{\eps_{j+1}} - \frac{\N{H_j y}}{\ell_j}.
\]
We have recovered the three terms on the left of \eqref{first-two} with the degree raised by one and the middle coefficient adjusted. We therefore define, for $1 \le j \le r$ and $y \in C^\infty(E_j)$,
\begin{equation}\label{energy}
\mathcal E_j(y) = q_j(K_j, y) + \left(2\alpha_{j+1} + \frac{4}{5}\right)\frac{\N{H_{j+1} D_j y}}{\ell_j} - \frac{\N{f_{j+1}^- D_j y}}{\eps_{j+1}}.
\end{equation}
The term $-\N{H_j y}/\ell_j$ from the second square combines with the corresponding term in \eqref{expand}. Discarding the two completed squares and $\alpha_j^2\N{H_j^*H_j y}/\ell_j$ gives the third comparison
\begin{equation}\label{mixed-bound}
q_j(P_j, y) + \frac{5}{6\eps_j}\N{f_j^+ y}
\ge \mathcal E_j(y) - \frac{\alpha_j\big(k_j(a) + k_j(b)\big) + 1}{\ell_j}\N{H_j y}.
\end{equation}
The increase in the middle coefficient now lets us absorb the last term in \eqref{mixed-bound} and pass from one degree to the next.

\begin{proposition}\label{prop:step}
For every $2 \le j \le r$, $x \in C^\infty(E_{j-1})$, and the unique smooth solution $y \in C^\infty(E_j)$ of \eqref{step},
\begin{equation}\label{monotone}
\mathcal E_j(y) \le \mathcal E_{j-1}(x).
\end{equation}
\end{proposition}

\begin{proof}
Put $w = D_{j-1}x$. By \eqref{energy}, the coefficient of $\N{H_j w}/\ell_{j-1}$ in $\mathcal E_{j-1}(x)$ exceeds the one in \eqref{first-two} by
\[
c_j - (1+\alpha_j) = 2\alpha_j + \frac45 - (1+\alpha_j) = \alpha_j - \frac15.
\]
Adding $(\alpha_j-1/5)\N{H_j w}/\ell_{j-1}$ to both sides of \eqref{first-two} and using \eqref{mixed-bound} on the right yields
\begin{equation}\label{remaining}
\begin{aligned}
\mathcal E_{j-1}(x)-\mathcal E_j(y)
&\ge \frac{1+\alpha_j}{\ell_{j-1}}\N{\rho_j H_j y - H_j w} + \frac{\alpha_j-1/5}{\ell_{j-1}}\N{H_j w} \\
&\quad - \frac{\alpha_j\big(k_j(a) + k_j(b)\big) + 1}{\ell_j}\N{H_j y}.
\end{aligned}
\end{equation}
For any vectors $U,V$ and any $\alpha\ge1/2$, completing squares gives
\begin{equation}\label{absorb}
\begin{aligned}
(1+\alpha)\N{U}+(\alpha-1/5)\N{V}-\frac{\alpha}{2}\N{U+V}&=\frac{2\alpha-1}{4}\N{U-V}+\frac1{20}\N{5U-V}\\
&\ge0 .
\end{aligned}
\end{equation}
This explains the choice of $5/6$ in \eqref{retained}. Its reciprocal $6/5$ in the first square at degree $j-1$ leaves the coefficient $\alpha_j-1/5$ in \eqref{remaining}, for which \eqref{absorb} holds down to $\alpha=1/2$. By \eqref{alpha-bound}, we may take $\alpha=\alpha_j$, $U=\rho_jH_jy-H_jw$ and $V=H_jw$. Since $U+V=\rho_jH_jy$, it remains to show
\begin{equation}\label{coefficient-test}
\frac{\alpha_j}{2}\ell_j\rho_j^2
\ge \ell_{j-1}\Big(\alpha_j\big(k_j(a)+k_j(b)\big)+1\Big).
\end{equation}
By \eqref{chord} and \eqref{st}, $\rho_j^2\ge4k_{j-1}(b)$ and $\ell_j k_{j-1}(b)=\ell_{j-1}k_j(b)+\eps_j$. Also, \eqref{width} gives $\ell_{j-1}\ell_j\le\eps_j$, while
\[
\alpha_j\eps_j-\ell_{j-1}
=\big(j(n+j-3)-\mu_{j-1}\big)(b-a)=(n-2)(b-a)\ge0 .
\]
Using one copy of $\alpha_j\eps_j$ for each of these bounds gives
\begin{align*}
\frac{\alpha_j}{2}\ell_j\rho_j^2
&\ge 2\alpha_j\ell_{j-1} k_j(b)+2\alpha_j\eps_j\\
&\ge \ell_{j-1}\big(\alpha_j(2k_j(b)+\ell_j)+1\big).
\end{align*}
Since $k_j(b)+\ell_j=k_j(a)$, this proves \eqref{coefficient-test} and hence \eqref{monotone}.
\end{proof}

At the last degree, $k_r(b)=0$. The remaining factor in the polynomial then leaves a curvature term that controls $f_{r+1}^-$ directly.

\begin{lemma}\label{lem:last}
For every $y\in C^\infty(E_r)$ we have $\mathcal E_r(y)\ge0$.
\end{lemma}

\begin{proof}
Put $w=D_r y$. Since $k_r(b)=0$ and $k_r(a)=\ell_r=\beta_{r+1}a$, we have
\begin{align*}
\ell_r q_r(K_r,y)
&=\ip{(S_{r+1}-\beta_{r+1}a)w}{w}\\
&=\N{D_{r+1}w}+\ip{(A_{r+1}-\beta_{r+1}a)w}{w}-\N{H_{r+1}w}
\end{align*}
by \eqref{two-orders}. Lemma~\ref{lem:defect} and \eqref{defect} give
\[
\N{f_{r+1}^- w}\le\Gamma_{r+1}(w)
\le\eps_{r+1}\ip{(A_{r+1}-\beta_{r+1}a)w}{w}.
\]
Substitution in \eqref{energy} now yields
\[
\ell_r\mathcal E_r(y)\ge
\N{D_{r+1}w}+\left(2\alpha_{r+1}-\frac15\right)\N{H_{r+1}w}
+\frac{1-\ell_r}{\eps_{r+1}}\N{f_{r+1}^-w}\ge0,
\]
since $\alpha_{r+1}\ge1/2$ and $\ell_r<1$.
\end{proof}

\begin{proof}[Proof of Proposition~\ref{prop:vanish}]
Assume \eqref{scale} and set $y_1=u=D_0 f$. For $2\le j\le r$, solve \eqref{step} for $y_j$ with $x=y_{j-1}$. Proposition~\ref{prop:step} and Lemma~\ref{lem:last} give
\[
\mathcal E_1(u)\ge\cdots\ge\mathcal E_r(y_r)\ge0.
\]
For $r=1$ only Lemma~\ref{lem:last} is needed. Since $H_1u=0$ by Lemma~\ref{lem:first-mode}, we have $P_1u=K_1u$. Applying \eqref{mixed-bound} with $\ell_1=\eps_1$, then \eqref{target} and Lemma~\ref{lem:defect}, gives
\[
0\le\ell_1\mathcal E_1(u)
\le\ell_1 q_1(K_1,u)+\frac56\N{f_1^+u}
\le -G(f)+\frac56G(f)=-\frac16G(f).
\]
Thus $G(f)=0$ by nonnegativity.
\end{proof}

Now we return to the original metric $g$ and the bounds \eqref{bounds}.

\begin{proof}[Proof of Theorem~\ref{main}]
Take $\lambda=n$ in \eqref{bounds}. By Takahashi's theorem~\cite{Tak}, $-\Delta_g x^\alpha=nx^\alpha$ for every $\alpha$. Under \eqref{eq:pinching}, Proposition~\ref{prop:vanish} gives $G(x^\alpha)=0$. Since $\sum_{\alpha=1}^{N+1}dx^\alpha\otimes dx^\alpha=g$ by isometry, summing \eqref{initG} gives
\[
0=\sum_{\alpha=1}^{N+1}G(x^\alpha)
=n^2\int_M\operatorname{tr}\big((Q-aI)(bI-Q)\big)\,d\mu_g .
\]
The endomorphism in the trace is positive semidefinite, so it vanishes everywhere. Thus every eigenvalue of $Q$ is $a$ or $b$. By \eqref{average-sec} the two values cannot occur at the same point, and connectedness gives $Q\equiv aI$ or $Q\equiv bI$. Applying \eqref{average-sec} once more gives $\sec_g\equiv a$ or $\sec_g\equiv b$.
\end{proof}

\begin{proof}[Proof of Theorem~\ref{intrinsic}]
Choose a nonzero real solution $f$ of $-\Delta_g f=\lambda f$. Under \eqref{eq:intrinsic}, Proposition~\ref{prop:vanish} gives \eqref{direction}. The regular points of $f$ are dense \cite{HS}, since $df=0$ on a nonempty open set would imply $f=0$ there by the equation, contradicting unique continuation~\cite{Ar}.

For $\kappa=a,b$, let $F_\kappa$ be the closed set where $Q$ has eigenvalue $\kappa$. The sets are disjoint by \eqref{average-sec}, and their union contains the dense set of regular points by \eqref{direction}. Connectedness now implies that one of them is all of $M$. Denote its endpoint by $\kappa$. The factor in \eqref{direction} associated with the other endpoint is everywhere invertible, so $Q\nabla f=\kappa\nabla f$. To identify $\ker(Q-\kappa I)$ with the $\kappa$-nullity space, set
\[
\mathscr K(X,Y,Z,W)=R(X,Y,Z,W)
-\kappa\big(\ip{X}{Z}\ip{Y}{W}-\ip{X}{W}\ip{Y}{Z}\big).
\]
If $Qv=\kappa v$, then $\mathscr K(v,X,v,X)=0$ for every $X$ by \eqref{average-sec}. Since $\mathscr K(v+tY,X,v+tY,X)$ has one sign, its derivative at zero vanishes. Polarizing the resulting identity $\mathscr K(v,X,Y,X)=0$ in $X$ shows that $\mathscr K(v,X,Y,Z)$ is alternating in $X,Y,Z$. The algebraic Bianchi identity forces it to vanish. The converse follows by taking a trace. Thus
\[
\mathcal N_p\coloneqq\{v\in T_pM:\mathscr K(v,\cdot,\cdot,\cdot)=0\}=\ker(Q_p-\kappa I).
\]
Suppose the minimum of $\dim\mathcal N_p$ is less than $n$. It is positive, and the open set where it is attained contains a regular point $p$ of $f$. By Maltz's theorem~\cite[Corollary~1]{Maltz}, the leaves of $\mathcal N$ in this set are complete and totally geodesic. In particular, the unit speed geodesic starting at $p$ with velocity $E_p=\nabla f(p)/|\nabla f(p)|$ stays in this set and is tangent to $\mathcal N$ for all time.\par
Since $\kappa>0$, the splitting tensor of $\mathcal N$ in this direction has no real eigenvalues by Gorodski and Guimar\~aes~\cite[Section 2]{GG}. Yet $E=\nabla f/|\nabla f|$ is a local unit section of $\mathcal N$ near $p$, so for $X,Y\in\mathcal N_p^\perp$ the splitting tensor satisfies
\[
\ip{C_{E_p}X}{Y}=-\ip{\nabla_X E}{Y}=-\frac{\nabla^2 f(X,Y)}{|\nabla f(p)|}.
\]
It is self-adjoint on a nonzero real vector space, a contradiction. Hence $\mathcal N_p=T_pM$ everywhere and $\sec_g\equiv\kappa$.
\end{proof}

\section*{AI Disclosure}
We discussed proof strategies with OpenAI Codex (GPT-6.3 Astra), focusing on the use of bundles of spherical harmonics and the construction and analysis of differential operators acting on their sections. Codex also helped derive estimates and draft parts of the proofs. We simplified the argument for surfaces and extended the intrinsic result to all dimensions. After carefully checking each proof and making sure we understood every step, we reorganized and rewrote the arguments to make the ideas and calculations easier to follow. We take full responsibility for the content of this paper.

\end{document}